\documentclass[11pt]{amsart}
\usepackage{booktabs}
\usepackage[top=1in, bottom=1in, left=1in, right=1in]{geometry}
\usepackage{amsmath,amsthm,amsfonts,amssymb,amscd, dsfont}
\usepackage{enumerate}
\usepackage{fancyhdr}
\usepackage{mathrsfs}
\usepackage{graphicx}
\usepackage{listings}
\usepackage{hyperref}

\usepackage{wasysym}

\usepackage{accents}

    \newcommand{\cone}[1]{\left\langle#1\right\rangle}
    \renewcommand{\subset}{\subseteq}

    \newcommand{\defset}[2]{\left\{#1\left|~#2\right.\right\}}
    \newcommand{\set}[1]{\left\{#1\right\}}
    \newcommand{\then}{\rightarrow}

\newtheorem{definition}{{Definition}}
\newtheorem{corollary}[definition]{{Corollary}}
\newtheorem{theorem}[definition]{{Theorem}}

\newtheorem{proposition}[definition]{{Proposition}}
\newtheorem*{claim}{Claim}

\newtheorem{lemma}[definition]{{Lemma}}
\newtheorem{question}[definition]{{Question}}

\author[O. Guzm\'an Gonz\'alez]{Osvaldo Guzm\'an Gonz\'alez}
\address{Centro de Ciencias Matem\'aticas, Universidad Nacional Aut\'onoma de M\'exico, Campus Morelia, 58089, Morelia, Michoac\'an, M\'exico.}
\email{oguzman@matmor.unam.mx}

\author[J. Navarro-Castillo]{Jareb Navarro-Castillo}
\address{Centro de Ciencias Matem\'aticas, Universidad Nacional Aut\'onoma de M\'exico, Campus Morelia, 58089, Morelia, Michoac\'an, M\'exico.}
\email{jareb@matmor.unam.mx}


\title{Ideals Dichotomies in the Solovay Model}

\begin{document}

\begin{abstract}
    We prove several dichotomies regarding ideals on $\omega$ in the Solovay model, which are based on the work on filter games by Laflamme. Our main tool is the Closed-Sets Covering Property (CCP) of Solecki, which holds by a Theorem of Todorcevic and Di Prisco. Our dichotomies are true in ZFC for analytic ideals. We also prove a characterization of the CCP principle with the determinacy of a game on the reals defined by Martin. 
\end{abstract}
\maketitle

\section{Introduction}

The Solovay model is the utopia where, in one side we have that the pathological counterexamples created with the Axiom of Choice does not exist, but there is enough amount of the Axiom of Choice to be able to develop Analysis, Topology and Descriptive Set Theory on the reals (or in any Polish space). That is why the Solovay model is one of the models most appreciated and studied by set theorists. Moreover, recent research on Forcing axioms and Descriptive Set Theory show that even if one is exclusively interested on ZFC (assuming AC), the Solovay model has a fundamental role in the Set Theory universe: see \cite{Aspero-Schindler} and \cite{larson_zapletal_geometric_2020}. 

The Solovay model is obtained by calculating $L(\mathbb{R})$ after forcing the collapse of an inaccessible cardinal to $\omega_1$ with finite conditions. There is also an elegant axiomatization due to Woodin, which can be consulted in \cite{CCP_Todorcevic_DiPrisco}.

With the aim to convince the reader of the elegant theory behind the Solovay model, we recall some of its most important properties.

\begin{theorem}
    The following hold in the Solovay model for any Polish space $X$.
    \begin{enumerate}
        \item Every set has the Perfect Set Property: for every $Y\subset X$, $Y$ is countable or has a perfect subset \cite{Solovay:Solovay_Model}.
        \item Every set has the Baire Property \cite{Solovay:Solovay_Model}.
        \item Every set is Lebesgue measurable \cite{Solovay:Solovay_Model}.
        \item Every set satisfies the Open Coloring Axiom \cite{CCP_Todorcevic_DiPrisco}: for every $Y\subset X$ and every open graph with edges $G\subset Y\times Y$, either there is a perfect set $P\subset Y$ with complete induced graph, or $Y$ can be expressed as a countable union of sets with independent induced graphs.
        \item Every set has the Closed-Sets Covering Property (CCP) \cite{CCP_Todorcevic_DiPrisco}: for every $Y\subset X$ and $\mathfrak{J}$ $\sigma$-ideal $\sigma$-generated by closed sets, either $Y\in \mathfrak{J}$ or there is $G\subset Y$ a $G_\delta$ set that does not belong to $\mathfrak{J}$. 
        \item Every set satisfies the Hurewicz Dichotomy \cite{CCP_Todorcevic_DiPrisco}.
        \item There are no MAD families \cite{TORNQUIST2018}. 
        \item The Todorcevic's Gap Dichotomy holds for every set \cite{Todorcevic1998-SolovayModel-gapDichotomy}.
        \item The Dependent Choice principle (DC) holds \cite{Solovay:Solovay_Model}.
        
    \end{enumerate}
\end{theorem}

In this work, we will study the structure of the ideals on $\omega$ in the Solovay model and prove some dichotomies about them. Our starting point is the work of Laflamme in \cite{laflamme1996_filter_games_combinatorial_properties_strategies} and the work of Laflamme and Leary in \cite{table_of_games_Laflamme_and_others}, where ideals are studied from the point of view of Infinite Game Theory. As a consequence of our work, we will have that an important part of these games are determined in the Solovay model. 

The basic properties of the Solovay model can be studied in \cite{Jech}, \cite{kanamori_1994_higher} and \cite{schindler_set_2014}. However, our main tool will be the CCP principle, introduced by Solecki in \cite{solecki1994covering}, which holds in the Solovay model (result due to Di Prisco and Todorcevic in \cite{CCP_Todorcevic_DiPrisco}). The work in \cite{CCP_Todorcevic_DiPrisco} due to Di Prisco and Todorcevic, and \cite{Todorcevic1996} due to Todorcevic was fundamental in the development of this paper.

We recommend the reader to consult \cite{Hrusak2011-CombinatoricsofFiltersandIdeals} and \cite{hrusak2017katetov_Borel} for preliminaries about ideals on $\omega$ and the Katetov order. 

Unless specified otherwise, all the deductions in this work will use only ZF+DC, except for the statements related to the Solovay model, where we will assume ZFC plus the existence of an inaccessible cardinal.   

\section{Notation and preliminaries}\label{section:notation-preliminaries}

The central subject in this work are ideal dichotomies, statements of the form: ``every ideal, in certain class, satisfies the property $P_1$ if and only if it satisfies the property $P_2$''. Where $P_1$ and $P_2$ are some ideals properties. Equivalently, we can state an ideal dichotomy as ``$\mathcal{I}$ satisfies one and only one of the properties, $P_1$ or $P_2$''. 

An ideal on a set $X$ is a non-empty collection of subsets of $X$, closed under subset and unions, and not containing $X$. We will only consider ideals $\mathcal{I}$ such that $ [X]^{<\omega}\subset \mathcal{I}$. The dual notion of ideal on $X$ is called filter on $X$: it is a non-empty collection of subsets of $X$, closed under supersets and intersections, and not containing $\emptyset$. We say that an ideal $\mathcal{I}$ is a $\sigma$-ideal if for every $\defset{A_n}{n\in\omega}\subset \mathcal{I}$, $\bigcup_{n\in\omega}A_n \in \mathcal{I}$. Denote by $P(X)$ to the power set of $X$. An ultrafilter on $X$ is a filter that is not contained in a different filter on $X$.

An ideal dichotomy corresponds to an equivalent filter dichotomy. In particular, we are going to study ideal dichotomies in the Solovay Model.

A topological space $E$ is said to be a Polish space if it is separable and completely metrizable. The spaces $2^\omega$ and $\omega^\omega$ are Polish spaces with their usual topology. A set $X\subset E$ is said to be $G_\delta$ if it is a countable intersection of open sets, it is $F_\sigma$ if it is a countable union of closed sets, and it is analytic (or a $\Sigma^1_1$ set) if it is the continuous image of a Polish space. See \cite{Kechris1995-classical-descriptive-set-theory} for more about Descriptive Set Theory.

An ideal $\mathfrak{J}$ on a Polish space $E$ is said to be $\sigma$-generated by closed sets if every element in $\mathfrak{J}$ is contained in a countable union of closed sets in $\mathfrak{J}$. Equivalently, $\mathfrak{J}$ has a base of $F_\sigma$ sets.   

A tree is a partial order $(T,\leq)$ with a maximum and such that for every $s\in T$ the suborder $\defset{t\in T}{t\geq s}$ is an inverse well order. For any set $X$, $X^{<\omega}$ is a tree with the inverse function extension order. We will only consider subtrees of trees $X^{<\omega}$: trees of the form $T\subset X^{<\omega}$, with the function extension order and such that for every $s\in T$ and $n<|s|$ we have $s\restriction_n \in T$, and for every $m\in \omega$ there exists $t\in T $ with $|t|=m$. 
Say that $x:\omega \to X$ is a branch of $T$ if $x= \bigcup B$ for some $B$ maximal $\leq$-chain\footnote{A maximal $\leq$-chain $B$ is also called a branch, but in this work we will deal only with the function produced by its union and only when it has length $\omega$.}.  
We denote $[T]$ as the set of all the branches of $T$. For every $n$, denote $T_n=\defset{t\in T}{|t|=n}$. For $s\in T$, denote $$\text{succ}(s) =\defset{t(n)}{n=|s|\wedge s\leq t \wedge (\forall z\in T)(s\leq z\then t\leq z)} \text{ and }$$
$$\cone{s}=\defset{x\in [T]}{s=x\restriction_{|s|}}.$$   
Although we do not specify the tree $T$ in this notation, it will be known by context. For $\mathcal{X}\subset [\omega]^{\omega}$, a $\mathcal{X}$-tree is a tree $T\subset \omega^{<\omega}$ with every $s\in T$ such that $\text{succ}(s)\in \mathcal{X}$.

We denote $\mathcal{F}_r = \defset{A\in \omega}{\omega\backslash A \text{ is finite}}$, this is a filter on $\omega$ called the Fr\'echet filter. For any ideal $\mathcal{I}$ on a set $X$, denote $\mathcal{I}^*=\defset{A\subset X}{(\exists B\in \mathcal{I})(A=X\backslash B)}$ and call it as the dual filter of $\mathcal{I}$. Write $\mathcal{I}^{<\omega}$ for the ideal on $[X]^{<\omega}\backslash\set{\emptyset}$ consisting of sets $Z$ such that there exists $A\in \mathcal{I}$ with $s\cap A\not=\emptyset$ for every $s\in Z$. Also, denote $\mathcal{I}^+=\defset{A\subset X}{A\not\in \mathcal{I}}$ and call it as the positive of $\mathcal{I}$; if $Y\subset P(\omega)$ and it is not specified that $Y$ is an ideal on $\omega$, then $Y^+$ denotes the set $\defset{A\subset \omega}{A\cap B \not=\emptyset \text{ for all }B\in Y }$.

An ultrafilter $\mathcal{U}$ on $\omega$ is selective (or Ramsey) if for every $\defset{X_n}{n\in \omega}$ partition of $\omega$, there is $n\in \omega$ such that $X_n\in \mathcal{U}$ or there is $X\in \mathcal{U}$ with $|X\cap X_n|<\omega$ for every $n\in \omega$. Equivalently, $\mathcal{U}$ is selective if for every $c:[\omega]^{2}\to \set{0,1}$ there exists some homogeneous $X\in \mathcal{U}$. $\mathcal{U}$ is said to be P-point if for every $\defset{A_n}{n\in \omega}\subset \mathcal{U}$ there exists $A\in \mathcal{U}$ such that $A\subset^* A_n$ for every $n\in \omega$, and it said to be Q-point if, for every $\defset{P_n}{n\in \omega}$ partition of $\omega$ into finite sets, there is $A\in \mathcal{U}$ such that $|A\cap P_n|\leq1$ for every $n\in \omega$. Every selective ultrafilter is always P-point and Q-point. 

\begin{definition}\label{definition 2: filters properties}
    Let $\mathcal{I}$ be an ideal on $\omega$.
    \begin{enumerate}
        \item $\mathcal{I}$ is countably generated if there exists $\defset{A_n}{n\in \omega}\subset  \mathcal{I}$ such that for every $A\in \mathcal{I}$ there is $n\in \omega$ such that $A\subset A_n$. 
        \item $ \mathcal{I} $ is a Q-ideal if for every $ \{ A_n \mid n \in \omega \} $ partition of $ \omega $ into finite sets, there exists $ A \in \mathcal{I} $ with $ |A_n\backslash A| \leq 1 $ for every $ n \in \omega $.
        
        \item $\mathcal{I}$ is $Q^+ [\omega]$ if for every $\defset{A_n}{n\in \omega}$ partition of $\omega$ into finite sets, there exists $A\in \mathcal{I}^+$ such that it intersects every $A_n$ in at most one element. 

        \item $\mathcal{I}$ is $\omega$-hitting if for every $\defset{X_n}{n\in \omega}\subset [\omega]^{\omega}$, there exists $A\in \mathcal{I}$ such that, for every $n$, $X_n\cap A$ is infinite.

        \item $\mathcal{I}$ is tight if for every $\defset{X_n}{n\in \omega}\subset \mathcal{I}^+$ there exists $A\in \mathcal{I}$ such that for any $n\in \omega$ $X_n\cap A \not= \emptyset$.

        \item $\mathcal{I}$ is  weakly Ramsey if every $\mathcal{I}^*$-tree has a branch with image in $\mathcal{I}^+$.
        
        \item $\mathcal{I}$ is  +-Ramsey if every $\mathcal{I}^{+}$-tree has a branch with image in $\mathcal{I}^+$.

        \item $\mathcal{I}$ is weak P-ideal if for every $\defset{X_n}{n\in \omega}\subset \mathcal{I}^*$ there is some $X\in \mathcal{I}^+$ such that $X\subset^*X_n$ for every $n\in\omega$.

        \item $\mathcal{I}$ is P$^+$(tree)-ideal if for every tree $T\subset ([\omega]^{<\omega})^{<\omega}$, which satisfies that for every $s\in T$ there exists $A_s \in \mathcal{I}^+$ with $[A_s]^{<\omega}\subset succ(s)$, has a branch with union of its image in $\mathcal{I}^+$.

        \item $\mathcal{I}$ is  Shelah-Stepr\={a}ns if for all $X \in (\mathcal{I}^{<\omega})^+$, there exists $A\in \mathcal{I}$, such that $x\subset A$ for infinitely many $x\in X$.       
    \end{enumerate}
\end{definition}

The notions in Definition \ref{definition 2: filters properties} were taken (although with different names or characterizations) from \cite[Definition 1]{table_of_games_Laflamme_and_others}.  We define all these properties for filters saying that a filter satisfies the property (for filters) if its dual satisfies the respective ideal property. For example, we say that a filter $\mathcal{F}$ is Shelah-Stepr\=ans if the ideal $\mathcal{F}^*$ is Shelah-Stepr\=ans. 

Some names of the concepts in Definition \ref{definition 2: filters properties} are different from \cite[Definition 1]{table_of_games_Laflamme_and_others}, for a more contemporary use. 
For example, our definition of $P^+(\text{tree})$ corresponds to their definition of $P^+$-filter. At the present, it is more common to define a $P^+$-ideal as an ideal $\mathcal{I}$ such that for every $\subset$-decreasing sequence $\defset{A_n}{n\in \omega}\subset \mathcal{I}^+$ there exists $A\in \mathcal{I}^+$ such that $A\subset^*A_n$ for every $n\in \omega$ (see \cite{Hrusak2011-CombinatoricsofFiltersandIdeals}). Note that the notion of P$^+$(tree)-ideal is the ``game version'' of P$^+$-ideal.

The following equivalence is stated as part of the definition of weak P-filter in \cite[Definition 1.2]{laflamme1996_filter_games_combinatorial_properties_strategies} and \cite[Definition 1]{table_of_games_Laflamme_and_others}.  We prove it for the reader convenience. 
\begin{proposition}
    An ideal $\mathcal{I}$ on $\omega$ is weak P-ideal if and only if for every tree $T\subset ([\omega]^{<\omega})^{<\omega}$, which satisfies that for every $s\in T$ there exists $A_s \in \mathcal{I}^*$ with $[A_s]^{<\omega}\subset succ(s)$, has a branch with union of its image in $\mathcal{I}^+$. 
\end{proposition}
\begin{proof} 
    First, assume that every tree $T$ as in the proposition has a branch with union of its image in $\mathcal{I}^+$ and let $\defset{X_n}{n\in \omega}\subset \mathcal{I}^*$. Define a tree $T$ such that for every $s\in T$ with $|s|=n$, $succ(s)= [X_n]^{<\omega}$. There exists $X \in \mathcal{I}^+$ which is the union of the image of some branch in $T$. Then, $X$ witnesses that $\mathcal{I}$ is a weak P-ideal for $\defset{X_n}{n\in \omega}$.

    Now, assume that $\mathcal{I}$ is a weak P-ideal. Let $T$ and $\defset{A_t}{t\in T}$ as it is stated in the proposition. Then there exists $X\in \mathcal{I}^+$ such that $X\subset^* A_t$ for every $t\in T$. We can index $T$ with $\omega^{<\omega}$ as $\defset{t^s}{s\in \omega^{<\omega}}$ such that $t^{s_0}_0 \leq t_1^{s_1}$ if and only if $s_0 \leq s_1$ for every $s_0,s_1 \in \omega^{<\omega}$. For every $n\in \omega$ define 
    \[
        H_n = \bigcap\defset{A_{t_s}}{|s|\leq n \text{ and } s(i)\leq n \text{ for all }i\in \text{dom}(s)}.
    \]
    There is a succession $\defset{n_i}{i\in \omega}$ such that, for every $i\in \omega$:
    \begin{enumerate}
        \item $n_{i+1} > n_i$ and
        \item $X\backslash n_{i+1} \subset H_{n_{i}}$.
    \end{enumerate}
    Now consider 
    \[
        Y_0 = X\cap \bigcup \defset{[n_i, n_{i+1})}{i \text{ is even}} \text{ and }
        Y_1 = X\cap \bigcup \defset{[n_i, n_{i+1})}{i \text{ is odd}}.
    \]
    Then, either $Y_0\in \mathcal{I}^+$ or $Y_1 \in \mathcal{I}^+$. We construct a branch $x\in [T]$ choosing at every step $n< n_{i+1}$ (with $i$ always odd or always even depending on the case) the fragment $X\cap [n_i, n_{i+1})$ which is available since $X\backslash n_i \subset H_{n_{i+1}}$. Therefore, $Y_j = \bigcup rng(x)$\footnote{ For $f$ a function, $rng(f)$ denote its image, i.e. the set $\defset{y}{(\exists x)(f(x)= y)}$.
}, with $j=0$ or $j=1$ depending on the case. 
      
\end{proof}

We consider important to mention that weakly Ramsey is not equivalent to locally selective, namely, for every $\defset{X_n}{n\in \omega}\subset \mathcal{I}$ there is some $X\in \mathcal{I}^+$ such that $X$ has exactly one element in $X_n$ for every $n\in\omega$. 
This is proved by Kwela in \cite{KWELA2015932}, using the ideal $\mathcal{WR}$ which we will define later in this section.   

Now, we recall the Kat\v{e}tov order, in order to characterize some of the previous notions.  Let $\mathcal{I}$ and $\mathcal{J}$ be ideals on $\omega$. Define the order $\mathcal{I}\leq_{K}\mathcal{J}$ if there is $f:\omega\to \omega$ such that, for every $I\in \mathcal{I}$, $f^{-1}[I]\in \mathcal{J}$. This is called Kat\v{e}tov order and was introduced in 1968 by Miroslav Katětov in \cite{Katetov1968}. Define the Kat\v{e}tov-Blass order as $\mathcal{I}\leq_{KB}\mathcal{J}$ if $\mathcal{I}\leq_{K} \mathcal{J}$ and there is a finite to one function witnessing the relation. Define the following ideals. 
\begin{itemize}
    \item $\mathcal{ED}=\defset{A\subset \omega\times\omega}{(\exists m,n)(\forall k >n)(|\defset{l}{(k,l)\in A}|\leq m)}$.
    \item $\mathcal{ED_{\text{fin}}}=\mathcal{ED}\restriction\Delta$, where $\Delta=\defset{(n,m)\in \omega\times\omega}{m\leq n}$.
    \item $\text{fin}\times\text{fin}=\defset{A\subset \omega\times \omega}{|\defset{n}{|(A)_n|=\omega}|<\omega}$.
    \item $nwd$ is the ideal on $\mathbb{Q}$ consisting of the nowhere dense subsets of $\mathbb{Q}$.
    \item $\mathcal{WR}$ is the ideal on $\omega\times\omega$ generated by vertical the lines and the homogeneous sets of the coloring $c:[\omega\times\omega]^2\to2$ where $c((i,j),(k,l))= 1$ if and only if $k\leq i+j$ when $(i,j)$ is below $(k,l)$ in the lexicographical order. This ideal was introduced by Kwela in \cite{KWELA2015932}.  
\end{itemize} For an ideal $\mathcal{I}$, we have the following characterizations: \begin{itemize}
    \item $\mathcal{I}$ is not $Q^+[\omega]$ if and only if $\mathcal{ED}_{\text{fin}}\leq_{KB} \mathcal{I}$ (see \cite{Hrusak2017:Ramsey_type_properties_of_ideals}),
    \item $\mathcal{I}$ is not weakly Ramsey if and only if $\mathcal{WR}\leq_K \mathcal{I}$ (see \cite{KWELA2015932}),
    \item  $\mathcal{I}$ is not a weak P-ideal if and only if $\text{fin}\times \text{fin} \leq_{K} \mathcal{I}$ (see \cite{Hrusak2017:Ramsey_type_properties_of_ideals}). 
\end{itemize}

The ideal dichotomies that we will study correspond to determinacy for particular games. These games were introduced by Laflamme in \cite{laflamme1996_filter_games_combinatorial_properties_strategies}. For families of sets $X, Y, Z$, denote $\mathfrak{G}(X, Y, Z)$ the game:
    \begin{center}
    \begin{tabular}{l|l|l|l|l|l|l}
    Player I  & $x_0 \in X$ &                     & $\dots$ & $x_n \in X$ &                     & $\dots$ \\ \hline
    Player II &             & $a_0\in P(x_0) \cap Y$ & $\dots$ &             & $a_n\in P(x_n) \cap Y$ & $\dots$
    \end{tabular},
    \end{center}
where player II wins the game if and only if $(a_n : n\in \omega) \in Z$. We say that the games $G_1$ and $G_2$ are dual if there is a winning strategy in $G_1$ for some player if and only if the other player has a winning strategy in $G_2$. The Axiom of Determinacy (denoted as AD) states that for every $X\subset \omega^\omega$, the game $\mathfrak{G}(\omega, \omega, X)$ is determined.

Laflamme studied filter games (equivalently ideal games) in \cite{laflamme1996_filter_games_combinatorial_properties_strategies} and \cite{table_of_games_Laflamme_and_others}, and characterize when they are determined. 
We will study, in the Solovay Model context, the dichotomies that characterize determinacy of some of the games in \cite[table 1]{table_of_games_Laflamme_and_others}.  
In particular, we will consider the games in Table \ref{tab:games}, where we write the ideal notions as where named in Definition \ref{definition 2: filters properties}, and with the Kat\v{e}tov order characterization if it was mentioned; 
and add that, $\mathcal{I}$ being not Shelah-Stepr\=ans, characterize that player II does not have a winning strategy in game $\mathfrak{G}(\mathcal{I}^*,[\omega]^{<\omega},\mathcal{I}^+)$, as it was proved in \cite[Proposition 12]{Brendle_Guzman_Hrusak_Raghavan_2025}.

\begin{table}[!ht]
    \centering
    \begin{tabular}{ccccc}
        \toprule
        Number & Game & Dual Game & I & II \\
        \midrule
        1 & $\mathfrak{G}(\mathcal{F}_r,\omega, \mathcal{I}^*)$ & $\mathfrak{G}(\mathcal{F}_{r}^{+} ,\omega, (\mathcal{I}^*)^c)$  & $\mathcal{I}$ not Q-ideal & Never \\
        2 & $\mathfrak{G}(\mathcal{F}_r,\omega, \mathcal{I}^+)$  & $\mathfrak{G}(\mathcal{F}_r^+,\omega, \mathcal{I})$  & $\mathcal{ED}_{\text{fin}}\leq_{KB} \mathcal{I}$ & $\mathcal{I}$ not $\omega$-hitting  \\
        3 & $\mathfrak{G}(\mathcal{I}^*,\omega, \mathcal{I})$  & $\mathfrak{G}(\mathcal{I}^+,\omega, \mathcal{I}^+)$ & $\mathcal{I}$ countable generated & $\mathcal{I}$ not $+$-Ramsey \\
        4 & $\mathfrak{G}(\mathcal{I}^+,\omega, \mathcal{I})$  & $\mathfrak{G}(\mathcal{I}^*,\omega, \mathcal{I}^+)$ & $\mathcal{I}$ is not tight & $\mathcal{WR}\leq_K \mathcal{I}$ \\

        5 & $\mathfrak{G}(\mathcal{I}^*,[\omega]^{<\omega}, \mathcal{I}^+)$  & $\mathfrak{G}(\mathcal{F}_r,\mathcal{I}, \mathcal{I}^*)$ & $\text{fin}\times \text{fin} \leq_{K} \mathcal{I}$ & $\mathcal{I}$ not Shelah-Stepr\=ans  \\

        6 & $\mathfrak{G}(\mathcal{I}^+,[\omega]^{<\omega}, \mathcal{I}^+)$  & None & $\mathcal{I}$ not P$^+$(tree)-ideal &  See Lemma \ref{5:lemma}
        \\
        \bottomrule
    \end{tabular}
    \caption{Games and respective strategies characterizations (corresponding to a fragment of table 1 in \cite{table_of_games_Laflamme_and_others}).}
    \label{tab:games}
\end{table} In this table, the first two columns have the games and their respective dual games, and the last two columns have the characterizations of the existence of winning strategies for player I and player II respectively (see \cite{laflamme1996_filter_games_combinatorial_properties_strategies}).

We resume the principal results in this work with the following theorem. 

\begin{theorem}
    In the Solovay Model, for every ideal $\mathcal{I}$ on $\omega$ the following holds. 
    \begin{enumerate}
        \item (Definable Ideal Dichotomy) For every filter $\mathcal{F}$ there is an $\mathcal{F}$-tree with only branches in $\mathcal{I}$ if and only if there is no $\mathcal{F}$-trees with only branches in $\mathcal{I}$.
        \item $\mathcal{I}$ is $\omega$-hitting if and only if $\mathcal{ED}_{\text{fin}}\leq_{KB} \mathcal{I}$.
        \item $\mathcal{I}$ is +-Ramsey if and only if it is countably generated.
        \item $\mathcal{I}$ is tight if and only if $\mathcal{WR}\leq_K \mathcal{I}$.
        \item (Category Dichotomy for Ideals) Either $\mathcal{I} \leq_K nwd$, or there exists $X\in \mathcal{I}^+$ such that $\mathcal{ED}\leq_K \mathcal{I}\restriction X $.
        \item $\mathcal{I}$ is Shelah-Stepr\=ans if and only if $\text{fin}\times \text{fin} \leq_{K} \mathcal{I}$.
        \item $\mathcal{I}$ is $P^+(tree)$ if and only if $\mathcal{I}$ is $F_\sigma$.
    \end{enumerate}
\end{theorem}
    
\section{Closed-Sets Covering Property}
    
    The following property will be central in this work.
        
    \begin{definition}\label{definition 1: ccp}
        For every Polish space $E$ and $X\subset E$, the Closed-Sets Covering Property for $X$ (denoted by CCP($X$)) states that: for every $\sigma$-ideal $\mathfrak{J}$ which is $\sigma$-generated by closed subsets of $E$, either $X\in \mathfrak{J}$, or there exists $G\subset X$ a $G_\delta$ set such that $G\not\in \mathfrak{J}$.

        The Closed-Sets Covering Property (denoted by CCP) states that: for every Polish space $E$ and $X\subset E$, $CCP(X)$ holds.
        
    \end{definition}

    The reader can find more information about the history of this property, and the classes of sets that satisfied it, in \cite[Introduction]{solecki1994covering}. In the same paper, Solecki proved that it holds for every analytic set. 
 
    \begin{theorem}[Solecki \cite{solecki1994covering}]\label{theorem_3_solecki_ccp_analytic_sets}
        Let $E$ be a Polish space and $X\subset E$ a $\Sigma_{1}^{1}$ set, then CCP($X$). 
    \end{theorem}
    
    The following two proposition are well-known, we write the proofs for the reader convenience. 

    \begin{proposition}\label{8:proposition:continuos_images_ccp}
        Let $X$ and $Y$ be Polish spaces, $f:X \to Y$ a continuous function and $X_0\subset X$. Then, $CCP(X_0)$ implies $CCP(f[X_0])$.
    \end{proposition}
    \begin{proof}
        Let $\mathfrak{J}$ be a $\sigma$-ideal on $Y$ $\sigma$-generated by closed sets. Consider $\mathfrak{J}'$ the $\sigma$-ideal on $X$ generated by the elements of $\defset{f^{-1}[C]}{C\in \mathfrak{J}}$. Since $f$ is continuous, then $\mathfrak{J}'$ is $\sigma$-generated by closed sets. 
        
        Apply $CCP(X_0)$ to $\mathfrak{J}'$. First consider the case $X_0 \in \mathfrak{J}'$. Let $C\in \mathfrak{J}$ such that $X_0 \subset f^{-1}[C]$. Then $f[X_0]\subset C$. Therefore $f[X_0] \in \mathfrak{J}$. Now, consider the case $X_0 \not \in \mathfrak{J}'$ and let $G_0\subset X_0$ be a $G_\delta$ set such that $G_0\not\in \mathfrak{J}'$. Then, $f[G_0]$ is an analytic subset of $f[X_0]$ and then, by \ref{theorem_3_solecki_ccp_analytic_sets}, $CCP(f[G_0])$ holds. Since $G_0\not \in \mathfrak{J}'$, then $f[G_0]\not\in \mathfrak{J}$. Thus, there exists $G\subset f[G_0]$ a $G_\delta$ set such that $G\not \in \mathfrak{J}$.
    \end{proof}

    \begin{proposition}\label{12:proposition}
        If $CCP(X)$ holds for every $X\subset \omega^\omega$, then $CCP$ holds. 
    \end{proposition}
    \begin{proof}
        Let $E$ be a Polish space, $Y \subset E$ and $I$ a  $\sigma$-ideal on $E$ $\sigma$-generated by closed sets. Let $\mathcal{F}$ be the family of closed subsets of $E$ that generates $I$.  There is $g:\omega^\omega \to E$ a continuos surjection \cite[Theorem 7.9]{Kechris1995-classical-descriptive-set-theory}. Let $X = g^{-1}(Y)$ and $J$ the $\sigma$-ideal $\sigma$-generated by the family of closed sets $\defset{g^{-1}(A)}{A\in \mathcal{F}}$. 
        By hypothesis, $CCP(X)$ holds. 
        If $X \in J$, then $Y\in I$ follows directly. Now assume that there exists $G\subset X$ a $G_\delta$ set such that $G\not \in J$. Then $g[G]$ is analytic and, by Theorem \ref{theorem_3_solecki_ccp_analytic_sets}, $CCP(g[G])$ holds. Since $G\not \in J$, then $g[G]\not\in I$, thus there exists $G_0\subset g[G]$ a $G_\delta$ set such that $G_0 \not\in I$.
    \end{proof}

    CCP is a very powerful property. If $X$ is a subset of some Polish space, and $CCP(X)$ holds, then $X$ satisfies the Perfect Set Property, the Baire Property and the Open Coloring Axiom. We state the following application as a theorem, since we will use it later. This was proved by Solecki in \cite[Corollary 8]{solecki1994covering}, although stated for the analytic case. 
     
    \begin{theorem}[Solecki \cite{solecki1994covering}]\label{11:theorem-HurewiczProperty}
        Let $E$ be a Polish space and $X\subset E$ such that $CCP(X)$ holds. Then for every $Y\subset E$ with $X\cap Y = \emptyset$, either there is an $F_\sigma$ set $Z\subset E$ such that $X\subset Z$ and $Y\cap Z = \emptyset$, or there is a perfect set $P\subset X\cup Y$ such that $P\cap Y$ is dense and countable in $P$. 
    \end{theorem}

    In particular, CCP is incompatible with the Axiom of Choice. See \cite{CCP_Todorcevic_DiPrisco} for these and other examples of  applications of CCP.

    Di Prisco and Todorcevic proved the following impressive theorem.

    \begin{theorem}[Di Prisco and Todorcevic \cite{CCP_Todorcevic_DiPrisco}]
        CCP holds in every Solovay model.
    \end{theorem}

    We copy the topology of $2^\omega$ in $P(\omega)$ by the map of characteristic functions. In order to save notation, we will consider every element of $2^\omega$ as an element in $P(\omega)$ and vice versa.  
    \newcommand{\ic}[1]{\text{ic}(#1)} 

    Lemma \ref{7:lemma_open_inters} and Proposition \ref{proposition_1_arbol} below were based in the proof of the Todorcevic's Gap Dichotomy \cite[Theorem 1]{Todorcevic1996}.   

\begin{lemma}\label{7:lemma_open_inters}
    Let $E$ be a Polish space and $X\subset E$. For every $\sigma$-ideal $\mathfrak{J}$  on  $E$ which is $\sigma$-generated by closed sets, the following are equivalent.
    \begin{enumerate}
        \item\label{inciso_00} There exists $G\subset X$ a $G_\delta$ subset of $E$, such that $G\not\in \mathfrak{J}$.
               
        \item\label{inciso_01} There exists $G\subset X$ a non empty 
        $G_\delta$  subset of $E$, such that for every $U\subset E$ open set, if $U\cap G \not=\emptyset$ then $U\cap G\not\in \mathfrak{J}$. 
    \end{enumerate}
\end{lemma}
\begin{proof}
    It is trivial that \ref{inciso_01} implies \ref{inciso_00}. Let $G_0$ be as in \ref{inciso_00}. Fixing a countable base $\mathcal{B}$ for the topology of $E$, we consider $\mathcal{E}= \defset{V\in \mathcal{B}}{V\cap G_0 \in \mathfrak{J}}$. Since $\mathfrak{J}$ is a $\sigma$-ideal, then $\bigcup_{V\in \mathcal{E}}V\cap G_0 \in \mathfrak{J}$.
    
    We claim that the $G_\delta$ set $G = G_0 \backslash \bigcup_{V\in \mathcal{E}}(V\cap G_0)= G_0\cap \bigcap_{V\in \mathcal{E}}(E\backslash V)$ satisfies \ref{inciso_01}. Let $U\subset E$ be an open subset such that $U\cap G \not=\emptyset$, then $U\not\in \mathcal{E}$, which means that $G_0\cap U\not\in \mathfrak{J}$. If $G\cap U \in \mathfrak{J}$, then  $G_0 \cap U \subset (G\cap U) \cup \bigcup_{V\in \mathcal{E}} V\cap G_0 \in \mathfrak{J}$, which is a contradiction.  
\end{proof}

We say that a set $X\subset 2^\omega$ is hereditary if for every $x,y \in 2^\omega$, if $x^{-1}(1)\subset y^{-1}(1)$ and $y\in X$, then $x\in X$. Analogously, every $X\subset P(\omega)$ is hereditary if for all $x,y\subset \omega$ with $x\subset y \in X$, we have that $x\in X$. Along this work we will identify $2^\omega$ and $P(\omega)$ as the same Polish space, as in the following proposition.

\begin{proposition}\label{proposition_1_arbol}
        Let $\mathfrak{J}$ be a $\sigma$-ideal   on  $2^\omega$ which is $\sigma$-generated by closed sets, and $X\subset 2^\omega$. Then the following are equivalent:
        \begin{enumerate}
            \item\label{1_inciso_00} There exists $G\subset X$ a $G_\delta$ subset of $2^\omega$, such that $G\not\in \mathfrak{J}$.
            \item\label{1_inciso_01} There exists a subtree $T\subset \omega^{<\omega}$, such that for every $s\in T$ there exists $X_s\not\in \mathfrak{J}$ a $G_\delta$ set in $2^\omega$ with $succ(s)=\bigcup X_s$, $X_s \subset  X$, 
            and for every $x\in [T]$ there exits $y\in X$ with $\text{rng}(x)\subset y$;
            in particular, if $X$ is hereditary then $\text{rng}(x)\in X$.
        \end{enumerate}
    \end{proposition}
    \begin{proof}
        The non-trivial implication is \ref{1_inciso_00} implies \ref{1_inciso_01}. Assume $G\subset X$ as in the second part of Lemma \ref{7:lemma_open_inters}. Consider $G= \bigcap_{n\in \omega} V_n$, with $V_n$ an open set for every $n\in \omega$. We construct a subtree $T\subset \omega^{<\omega}$, $\defset{y_s}{s\in T\backslash \set{\emptyset}}\subset 2^{\omega}$, $\defset{t_s}{s\in T\backslash \set{\emptyset}}\subset 2^{<\omega} $ and $\defset{X_s}{s\in T}\subset P(2^\omega)$ with the following properties. 
            \begin{enumerate}[(a)]
                \item For every $s\in T$, we have that $X_s\not\in \mathfrak{J}$ is a $G_\delta$ subset of $G$ and $succ(s)=\bigcup X_s$.
                \item For every $n\in \omega\backslash\set{0}$ and $s\in T_n$ the following conditions hold:  
                \begin{enumerate}
                    \item $\text{rng}(s)\subset t_s^{-1}(1)$, 
                    \item $\langle t_s \rangle \subset V_0\cap\dots\cap V_{n-1} $, and 
                    \item$y_s \in  \cone{t_s}  \cap G$.
                \end{enumerate}
                
                \item For all $s_0, s_1\in T$, if $s_0 \subset s_1$, then $t_{s_0}\subset t_{s_1}$.
            \end{enumerate}
        
        We start with $T_0 = \set{\emptyset}$ and $T_1 = \defset{(k)}{k\in \bigcup G}$, where $(k)$ is the succession of length $1$ with only the value $k\in \omega$. Let $X_\emptyset=G$. Now, for every $(k)\in T_1$, consider $y_{(k)}\in G$ with $k \in y_{(k)}$. Choose $t_{(k)}\in 2^{<\omega}$ such that $t_{(k)} \subset y_{(k)}$ and $\cone{t_{(k)}} \subset V_0$. There exists such $t_{(k)}$ because $y_{(k)}\in V_0$. Since $y_{(k)} \in \cone{t_{(k)}}\cap G$, then $\cone{t_{(k)}}\cap G \not\in \mathfrak{J}$. Assume that we have constructed $s\in T_n$, $\defset{y_{(s|_m)}}{m\leq n}$ and $\defset{t_{(s|_m)}}{m\leq n}$ for $n\geq 1$, with the required conditions. 
        Since $y_s \in \cone{t_s} \cap G$, then $\cone{t_s} \cap G \not\in \mathfrak{J}$. We make $succ(s)= \bigcup(\cone{t_s} \cap G)$, and $X_s= \cone{t_s} \cap G$. If $k \in succ(s)$, then there exists $y_{s \frown k}\in \cone{t_s} \cap G$ such that $k\in y_{s \frown k}$. 
        Since $y_{s \frown k}$ belongs to $G$, there exists $t_{s \frown k}\in 2^{<\omega}$ initial segment of $y_{s \frown k}$, extending $t_s$, such that $\cone{t_{s \frown k}}\subset \bigcap_{i=0}^{n} V_i$, and $rng(s\frown k) \subset t_{s \frown k}^{-1}(1)$. Observe we can choose every $y_s$ since we are assuming DC. 

        Let $x\in [T]$. Then, $x\subset \bigcup \defset{t_{x|_{n}}}{n\in \omega}$. From the construction, we have that $\bigcup \defset{t_{x|_{n}}}{n\in \omega} \in G$, because $t_{x|_{n}} \subset \bigcap_{i=0}^{n} V_i$, for every $n\in \omega$.

    \end{proof}

    The following result is our main tool for proving the dichotomies in section \ref{section:dichotomies}.

    \begin{corollary}\label{corollary:main-tool}
        Let $X\subset P(\omega)$ hereditary such that $CCP(X)$ holds, and $\mathfrak{J}$ a $\sigma$-ideal on $P(\omega)$ $\sigma$-generated by closed sets. Then one of the following holds.
        \begin{enumerate}
            \item $X\in \mathfrak{J}$.
            \item There exists a subtree $T\subset \omega^{<\omega}$, such that for every $s\in T$ there exists $X_s\not\in \mathfrak{J}$ a $G_\delta$ set in $2^\omega$ with $succ(s)=\bigcup X_s$, $X_s \subset  X$, and $\text{rng}(x)\in X$ for every $x\in [T]$.
        \end{enumerate}
    \end{corollary}

\section{Dichotomies}\label{section:dichotomies}

We will prove (assuming CCP for suitable families of sets) that the dichotomies corresponding to the games in Table \ref{tab:games} hold. In each case, we already know that only one of the properties can hold, since these characterize the determinacy for different players in the respective game in Table \ref{tab:games}. 

Observe that for every $A\subset \omega$, $P(A) = \defset{X\subset \omega}{X\subset A}$ is a closed subset of $P(\omega)$.

\begin{theorem}\label{16:theorem_general_game}
    Let $Y\subset P(\omega)$ and $\mathcal{I}$ an ideal on $\omega$ such that $CCP(\mathcal{I})$ holds. Then one and only one of the followings holds. 
    \begin{enumerate}
        \item There is a $Y$-tree with only branches in $\mathcal{I}^+$.
        \item There is a $Y^+$-tree with only branches in $\mathcal{I}$.
    \end{enumerate}
    Equivalently, the game $\mathfrak{G}(Y,\omega,\mathcal{I})$ is determined. 
\end{theorem}
\begin{proof}
    Consider $\mathfrak{J}$ the $\sigma$-ideal $\sigma$-generated by the family of closed sets $\defset{P(\omega\backslash A)}{A\in Y}$. We apply $CCP(\mathcal{I})$ to $\mathfrak{J}$. 

    If $\mathcal{I}\in \mathfrak{J}$, then there is $\defset{A_n}{n\in \omega}\subset Y$ such that $\mathcal{I}\subset \bigcup_{n\in \omega} P(\omega\backslash A_n)$, thus for every $B\in \mathcal{I}$ there is $n\in \omega$ such that $B\cap A_n = \emptyset$. Define $T\subset \omega^{<\omega}$ such that, for every $s\in T$, $succ(s)=A_n$ always that $|s|=n$. We conclude that $T$ is a $Y$-tree with only branches in $\mathcal{I}^+$: suppose that there is $x\in [T]$ with $rng(x) \in \mathcal{I}$, then $rng(x)\cap A_n = \emptyset$ for some $n\in\omega$, but this is a contradiction since by construction of $T$ we have that $x(n) \in A_n$.  

    Now, assume $\mathcal{I}\not\in \mathfrak{J}$. Let $T\subset \omega^{<\omega}$ and $\defset{X_s}{s\in T}$ be as in Corollary \ref{corollary:main-tool}. Then every branch in $T$ belongs to $\mathcal{I}$. Since $X_s \not\in \mathfrak{J}$ for every $s\in T$, we have that $X_s \not\subset P(\omega\backslash A)$ for every $A\in Y$, then there is $x\in X_s$ such that $x\cap A\not=\emptyset$, thus $A \cap (\bigcup X_s) \not=\emptyset$. Therefore $succ(s)\cap A \not= \emptyset$ for every $s\in T$ and $A\in Y$, and we conclude that $T$ is a $Y^+$-tree with only branches in $\mathcal{I}$. 
\end{proof}

\begin{theorem}[Definable Ideal Dichotomy]\label{17:theorem}
    Let $\mathcal{F}$ be a filter on $\omega$ and $\mathcal{I}$ an ideal on $\omega$ such that $CCP(\mathcal{I})$ holds. Then there is one and only one of the following trees. 
    \begin{enumerate}
        \item an $\mathcal{F}$-tree with only branches in $\mathcal{I}$.
        \item an $\mathcal{F}^+$-tree with only branches in $\mathcal{I}^+$.
    \end{enumerate}
\end{theorem}
\begin{proof}
    We apply Theorem \ref{16:theorem_general_game} with $Y=\mathcal{F}^+$. Observe that $(\mathcal{F}^+)^+ = \mathcal{F}$.
\end{proof}

In \cite{HRUŠÁK_SHIBAKOV_2026}, Hru\v{s}\'ak and Shibakov proved that the dichotomy in Theorem \ref{17:theorem} holds if and only if the game $\mathfrak{G}(\mathcal{F}, \omega, \mathcal{I}^+)$ is determined. This game is the dual of $\mathfrak{G}(\mathcal{F}^+, \omega, \mathcal{I})$, thus we can use the game version of Theorem \ref{16:theorem_general_game} to prove Theorem \ref{17:theorem}. In \cite{HRUŠÁK_SHIBAKOV_2026}, the Definable Ideal Dichotomy is used in the study of countable topological groups. Now, by Theorem \ref{17:theorem}, we can apply the dichotomy in the analytic case. 

\begin{corollary}\label{19:corollary}
    For every filter $\mathcal{F}$ on $\omega$ and $\mathcal{I}$ an ideal on $\omega$ such that $CCP(\mathcal{I})$ holds, we have that one and only one of the followings holds.
    \begin{itemize}
        \item There is an $\mathcal{F}$-tree with only branches in $\mathcal{I}^+$.
        \item There is an $\mathcal{F}^+$-tree with only branches in $\mathcal{I}$.
    \end{itemize}
\end{corollary}

\begin{corollary}\label{18:theorem}
    Let $\mathcal{F}$ be a filter on $\omega$ and $\mathcal{I}$ an ideal on $\omega$ such that $CCP(\mathcal{I})$ holds. Then one and only one of the followings holds. 
    \begin{enumerate}
        \item There is an $\mathcal{F}$-tree with only branches in $\mathcal{I}^+$.
        \item There is an $\mathcal{F}$-tree with only branches in $\mathcal{I}$.
        \item There is an $\mathcal{F}^+$-tree with only branches in $\mathcal{I}$ and
        an $\mathcal{F}^+$-tree with only branches in $\mathcal{I}^+$.
    \end{enumerate}
\end{corollary}
\begin{proof}
    Suppose that the third statement does not hold. 
    Apply Theorem \ref{17:theorem} to $\mathcal{F}$ and $\mathcal{I}$. Then we have the following dichotomy: 
    \begin{itemize}
        \item either there is an $\mathcal{F}$-tree with only branches in $\mathcal{I}$,
        \item or there is an $\mathcal{F}^+$-tree with only branches in $\mathcal{I}^+$.
    \end{itemize}

    Now, apply Corollary \ref{19:corollary} and we obtain that one and only one of the followings holds.
    \begin{itemize}
        \item There is an $\mathcal{F}$-tree with only branches in $\mathcal{I}^+$.
        \item There is an $\mathcal{F}^+$-tree with only branches in $\mathcal{I}$.
    \end{itemize}

    Since we are assuming that either there is no $\mathcal{F}^+$-trees with only branches in $\mathcal{I}$ or there is no $\mathcal{F}^+$-trees with only branches in $\mathcal{I}^+$, then we conclude that either there is an $\mathcal{F}$-tree with only branches in $\mathcal{I}$ or there is an $\mathcal{F}$-tree with only branches in $\mathcal{I}^+$.

    Now, observe that we cannot have that the third statement holds at the same time than any of the other two statements in the proposed trichotomy because it would contradict one of the stated dichotomies in this proof. Also, an $\mathcal{F}$-tree with only branches in $\mathcal{I}$ is also an $\mathcal{F}^+$-tree with only branches in $\mathcal{I}$. Thus, by the second dichotomy, we cannot have at the same time that there is an $\mathcal{F}$-tree with only branches in $\mathcal{I}$ and an $\mathcal{F}$-tree with only branches in $\mathcal{I}^+$. We conclude that only one of the three statements holds. 

\end{proof}

The trichotomy in Theorem \ref{18:theorem} was also was studied in \cite{HRUŠÁK_SHIBAKOV_2026}, where it was proved assuming that the games $\mathfrak{G}(\mathcal{F}, \omega, \mathcal{I}^+)$ and $\mathfrak{G}(\mathcal{F}^+, \omega, \mathcal{I}^+)$ are determined, thus we can apply again the game version of Theorem \ref{16:theorem_general_game} to prove it since the game $\mathfrak{G}(\mathcal{F}^+, \omega, \mathcal{I}^+)$ is the dual game of $\mathfrak{G}(\mathcal{F}, \omega, \mathcal{I})$.

Observe that Theorem \ref{16:theorem_general_game} implies directly that the games 2, 3 and 4 in table \ref{tab:games} are determined, thus the respective dichotomies hold. For convenience of the reader and to illustrate the use of the Corollary \ref{corollary:main-tool}, we will write the proofs of those dichotomies without call Theorem \ref{16:theorem_general_game}.  

\begin{theorem}
    Let $\mathcal{I}$ be an ideal on $\omega$ such that $CCP(\mathcal{I})$ holds, then the following are equivalent: 
    \begin{enumerate}
        \item $\mathcal{I}$ is $\omega$-hitting,
        \item  $\mathcal{ED}_{\text{fin}}\leq_{KB} \mathcal{I}$. 
    \end{enumerate}
\end{theorem}
\begin{proof}
    By the characterizations with the existence of winning strategies in table \ref{tab:games}, we have that $\mathcal{ED}_{\text{fin}}\leq_{KB} I$ implies that $I$ is $\omega$-hitting. This can also be proved directly by definition of the properties. Now, we prove that, assuming $CCP(\mathcal{I})$, either $\mathcal{ED}_{\text{fin}}\leq_{KB} I$ or $\mathcal{I}$ is not $\omega$-hitting. 
     
    We consider $\mathfrak{J}$ as the ideal $\sigma$-generated by the sets $P(A)$ where $A$ and $\omega\backslash A$ are infinite subsets of $\omega$. We apply $CCP(\mathcal{I})$ to $\mathfrak{J}$.

    If $\mathcal{I} \in \mathfrak{J}$, then there exists $\defset{A_n}{n\in \omega}$ such that, for every $n\in \omega$, $A_n$ and $\omega\backslash A_n$ are infinite subsets of $\omega$, and $\mathcal{I} \subset \bigcup_{n\in \omega} P(A_n)$. Therefore, for every $A\in\mathcal{I}$ there exists $n\in \omega$ such that $A \subset A_n$, then $\defset{\omega\backslash A_n}{n\in \omega}$ witnesses that $\mathcal{I}$ is not $\omega$-hitting. 
    
    Now, we consider the case $\mathcal{I} \not\in \mathfrak{J}$. Let $T\subset \omega^{<\omega}$ and $\defset{X_s}{s\in T}$ be as in Corollary \ref{corollary:main-tool}.

    \begin{claim}
        For every $Y \subset P(\omega)$, if $Y\not\in\mathfrak{J}$ then $\bigcup Y \in \mathcal{F}_r$
    \end{claim}
    \begin{proof}We have that $\bigcup Y$ is infinite because $\mathfrak{J}$ contains every finite set, and if $\bigcup Y \not \in \mathcal{F}_r$, then $P(\bigcup Y)$ witnesses that $Y\in \mathfrak{J}$, a contradiction. \end{proof}
    
    Then, $\bigcup X_s \in \mathcal{F}_r$ for every $s\in T$. Consider the strategy $E$ for player I in the game $\mathfrak{G}(\mathcal{F}_r,\omega,\mathcal{I}^+)$, coded by $T$: first I plays $X_\emptyset$ and if II has played $a_0, a_1,\dots, a_{n-1}$ consecutively, then I will play  $X_{(a_0,\dots, a_{n-1})}$. We write the strategy in table notation as follows:
    \begin{center}
    \begin{tabular}{l|l|l|l|l|l|l}
    Player I  & $X_\emptyset$ &                     & $\dots$ & $X_{(a_0,\dots,a_{n-1})}$ &                     & $\dots$ \\ \hline
    Player II &             & $a_0\in X_\emptyset$ & $\dots$ &             & $a_n\in X_{(a_0,\dots,a_{n-1})}$ & $\dots$
    \end{tabular}.
    \end{center}
    Since every branch of $T$ belongs to $\mathcal{I}$, then $E$ is a winning strategy. Remember that the existence of such a strategy is equivalent to $\mathcal{I}$ being not $Q^+[\omega]$ (see table \ref{tab:games}).

\end{proof}

Hru\v{s}\'ak, Meza, Th\"ummel and Uzc\'ategui proved that the previous dichotomy holds for analytic ideals (see \cite{HRUSAK20172022}). It is unknown whether it is consistent with ZFC that every ideal on $\omega$ satisfies such dichotomy.  

\begin{theorem}
    Let $\mathcal{I}$ be an ideal on $\omega$ such that $CCP(\mathcal{I})$ holds. Then the following are equivalent:
    \begin{enumerate}
        \item $\mathcal{I}$ is +-Ramsey,
        \item $\mathcal{I}$ is countably generated.
    \end{enumerate}
\end{theorem}
\begin{proof}
    By the characterizations with the existence of winning strategies in table \ref{tab:games}, every countable generated ideal is +-Ramsey at the same time. This is also a consequence of Proposition II.1 in \cite{Hrusak2000}. Also, it can be proved directly by definition of the properties. Now, we only need to prove that, assuming $CCP(\mathcal{I})$, the ideal $\mathcal{I}$ is either countable generated or not +-Ramsey. 

    We consider $\mathfrak{J}$ as the ideal $\sigma$-generated by the sets $P(A)$ with $A \in \mathcal{I}$. We apply $CCP(\mathcal{I})$ to $\mathfrak{J}$.

    If $\mathcal{I} \in \mathfrak{J}$, then there exists $\defset{A_n}{n\in \omega}\subset P(\omega)$ such that $\mathcal{I}\subset\bigcup_{n\in \omega}P(A_n)$. Then $\defset{ A_n}{n\in \omega}$ witnesses that $\mathcal{I}$ is countable generated. 
    
    Now, we consider the case $\mathcal{I} \not\in \mathfrak{J}$. Let $T\subset \omega^{<\omega}$ and $\defset{X_s}{s\in T}$ be as in Corollary \ref{corollary:main-tool}. 
    
    \begin{claim}
        For every $Y \subset [\omega]^{\omega}$, if $Y\not\in\mathfrak{J}$ then we have that $\bigcup Y \in \mathcal{I}^+$
    \end{claim}
    \begin{proof}
        If not, $P(\bigcup Y)$ witnesses that $Y\in \mathfrak{J}$, and that is a contradiction.  
    \end{proof}
    
    Since every branch of $T$ belongs to $\mathcal{I}$, then $T$ testifies that $\mathcal{I}$ is not +-Ramsey.  
\end{proof}

In \cite{Hrusak2000}, Hru\v{s}\'ak proved (in ZFC) that there are +-Ramsey ideals that are not countable generated, hence the previous dichotomy does not hold if we assume the Axiom of Choice. 
The first author proved that there is a +-Ramsey MAD family (see  \cite{Guzman2019PlusRamseyMAD}).

\begin{theorem}\label{theorem:for_category_dichotomy}
    Let $\mathcal{I}$ be an ideal on $\omega$ such that $CCP(\mathcal{I})$ holds. Then the following are equivalent:\begin{enumerate}
        \item  $\mathcal{I}$ is tight,
        \item $\mathcal{WR}\leq_K \mathcal{I}$.
    \end{enumerate} 
\end{theorem}
\begin{proof}
    By the characterizations with the existence of winning strategies in table \ref{tab:games}, if $\mathcal{WR}\leq_{K} I$ then $I$ is tight. This can also be proved directly. Now, we prove that, assuming $CCP(\mathcal{I})$, the ideal $\mathcal{I}$ is either not tight or $\mathcal{WR} \leq_K \mathcal{I}$. 

    We consider $\mathfrak{J}$ as the ideal $\sigma$-generated by the sets $M_A$ with $A \in \mathcal{I}^+$, where $M_A= P(\omega\backslash A)$. We apply $CCP(\mathcal{I})$ to $\mathfrak{J}$.

    If $\mathcal{I} \in \mathfrak{J}$, then there exists $\defset{A_n}{n\in \omega}\subset \mathcal{I}^+$ such that $\mathcal{I} \subset \bigcup_{n\in \omega} M_{A_n}$. The succession  $\defset{A_n}{n\in \omega}\subset \mathcal{I}^+$ witnesses that $\mathcal{I}$ is not tight.

    \begin{claim}
       If $H\subset P(\omega)$ with $H \not\in \mathfrak{J}$, then $\bigcup H \in \mathcal{I}^*$
    \end{claim}
    \begin{proof}
        Since $H\not\in \mathfrak{J}$, we have $\omega\backslash(\bigcup H)\not\in \mathcal{I}^+$ because $H\subset M_{\omega\backslash\bigcup H}$. Therefore $\bigcup H \in \mathcal{I}^*$.
    \end{proof}

    If $\mathcal{I} \not\in \mathfrak{J}$, the respective tree $T\subset \omega^{<\omega}$ from 
    Corollary \ref{corollary:main-tool} 
    witnesses that $\mathcal{I}$ is not weakly Ramsey, because every branch of $T$ belongs to $\mathcal{I}$, and for every $s\in T$, we have $X_s\not\in \mathfrak{J}$, and then $succ(s)=\bigcup X_s \in \mathcal{I}^*$. In \cite{KWELA2015932}, Adam Kwela proved that being not weakly Ramsey is equivalent to  $\mathcal{WR}\leq_K \mathcal{I}$. 
    
\end{proof}

Now we apply Theorem \ref{theorem:for_category_dichotomy} for generalizing the Category Dichotomy in \cite{hrusak2017katetov_Borel}. For this, we first stablish the following lemma. 

\begin{lemma}\label{15:lemma_restrictions_on_ideal_and_CCP}
    Let $\mathcal{I}$ be an ideal on $\omega$ such that $CCP(\mathcal{I})$ holds. Then $CCP(\mathcal{I}\restriction X)$ holds for every $X\subset \omega$.  
\end{lemma}
\begin{proof}
    It is well known that the map 
    \begin{align*}
        f_X: P(\omega) & \rightarrow  P(\omega) \\
            A & \mapsto A\cap X
    \end{align*}
    is continuous for any $X\subset \omega$, and  $f_X[\mathcal{I}]=\mathcal{I}\restriction X$. Then $CCP(\mathcal{I})$ implies $CCP(\mathcal{I}\restriction X)$ by Proposition \ref{8:proposition:continuos_images_ccp}.
\end{proof}

\begin{theorem}
    Let $\mathcal{I}$ be an ideal on $\omega$ such that $CCP(\mathcal{I})$ holds. Then $\mathcal{I}$ satisfies the Category Dichotomy, i.e. one of the following holds:
    \begin{enumerate}
        \item $\mathcal{I} \leq_K nwd$,
        \item there exists $X\in \mathcal{I}^+$ such that $\mathcal{ED}\leq_K \mathcal{I}\restriction X$.
    \end{enumerate}

In particular, the Category Dichotomy holds for analytic ideals and for every ideal in the Solovay Models.
\end{theorem}
\begin{proof}

    The following is proved in the proof of the Category Dichotomy in \cite{hrusak2017katetov_Borel} for any hereditarily meager ideal $\mathcal{I}$.
    \begin{enumerate}
        \item If player II has a winning strategy in $\mathfrak{G}((\mathcal{I}\restriction X)^*, X, (\mathcal{I}\restriction X)^+)$ for every $X\in \mathcal{I}^+$, then $\mathcal{I} \leq nwd$.
        \item If player I has a winning strategy in $\mathfrak{G}(\mathcal{I}^*, \omega, \mathcal{I}^+)$, then there is $X\in \mathcal{I}^+$ with $\mathcal{ED}\leq_K \mathcal{I}\restriction X$.
    \end{enumerate}

    We know that $CCP(Y)$ implies that $Y$ has the Baire Property for every $Y\subset P(\omega)$. By Lemma \ref{15:lemma_restrictions_on_ideal_and_CCP} we have that $CCP(\mathcal{I}\restriction X)$ holds for every $X\subset \omega$. Hence, by Talagrand's Theorem (see Theorem \ref{1}), we obtain that $\mathcal{I}$ is hereditarily meager.  

    Thus is enough to prove that $\mathfrak{G}((\mathcal{I}\restriction X)^*, X, (\mathcal{I}\restriction X)^+)$ is determined for every $X\in \mathcal{I}^+$ for having that $\mathcal{I}$ satisfies the Category Dichotomy: if there is $X\in \mathcal{I}^+$ such that player I does not have a winning strategy in $\mathfrak{G}((\mathcal{I}\restriction X)^*, X, (\mathcal{I}\restriction X)^+)$, then player I has a winning strategy for that game, hence it has a winning strategy in $\mathfrak{G}(\mathcal{I}^*, \omega, \mathcal{I}^+)$ since $\mathcal{I}\restriction X \subset \mathcal{I}$ and the same strategy works.

    The proof in \cite{hrusak2017katetov_Borel} uses the Borel Determinacy and the fact that if $\mathcal{I}$ is Borel then $\mathcal{I}\restriction X$ is also Borel for any $X \in \mathcal{I}^+$. The same follows under the CCP assumption by Lemma \ref{15:lemma_restrictions_on_ideal_and_CCP} and the fact that $CCP(\mathcal{I}\restriction X)$ implies the determinacy of $\mathfrak{G}((\mathcal{I}\restriction X)^*, X, (\mathcal{I}\restriction X)^+)$ by Theorem \ref{theorem:for_category_dichotomy} and table \ref{tab:games}. Hence $CCP(\mathcal{I})$ implies that $\mathcal{I}$ satisfies the Category Dichotomy.

\end{proof}

Recently Alan Dow, Ra\'ul Figueroa,
Michael Hru\v{s}\'ak and the first author proved the existence of counter examples for the Category Dichotomy in ZFC. In particular, the selected counter example is tight and without restrictions above $\mathcal{ED}$ in the Kat\v{e}tov order.

For $X\subset P(\omega)$, denote $[X]_{<\omega}=\defset{[A]^{<\omega}}{A\in X}$. We will consider $P([\omega]^{<\omega})$ with the usual topology, fixing $\defset{d_n}{n\in \omega}$ an enumeration of $[\omega]^{<\omega}$. The family of basic open sets is $\defset{\mathcal{O}_s}{s\in 2^{<\omega}}$, where $$\mathcal{O}_s = \defset{D\subset [\omega]^{<\omega}}{(\forall i<|s|)(d_i\in D \text{ if and only if }s(i)=1)}$$ 
for $s\in 2^{<\omega}$.
With this topology $P([\omega]^{<\omega})$ is homeomorphic to $2^\omega$, hence it is a Polish Space. 

\begin{lemma}
   For every $X\subset P(\omega)$, $CCP(X)$ implies $CCP([X]_{<\omega})$.
\end{lemma}
\begin{proof}
   Observe that, by Proposition \ref{8:proposition:continuos_images_ccp}, we only need to prove that the map $\phi: P(\omega) \to P([\omega]^{<\omega})$, with $\phi(A)= [A]^{<\omega}$, is continuous. For this, we will prove that $\phi^{-1}[\mathcal{O}_s]$ is open for every $s\in 2^{<\omega}$.

   Let $A\in \phi^{-1}[\mathcal{O}_s]$. Then, for every $i<|s|$, $d_i \in [A]^{<\omega}$ if and only if $s(i)=1$.  Let $k=max(\bigcup_{i<|s|} d_i)+1$, and $s':k\to 2$ such that, for every $j<k$, $s'(j)=1$ if and only if $j\in A$. Then, $$A\in \defset{B\subset \omega}{(\forall j<k)(j \in B \text{ if and only if } s'(j)=1)} \subset \phi^{-1}[\mathcal{O}_s].$$ Therefore, $\phi$ is continuous. 
   
\end{proof}

In the following theorem we study the dichotomy: $\mathcal{I}$ is Shelah-Stepr\=ans if and only if $fin\times fin \leq_K \mathcal{I}$. At the moment it is unknown if it is consistent with ZFC that this dichotomy holds for every ideal on $\omega$.

We will use the following characterization of the Shelah-Stepr\=ans property, that follows directly by \cite[Corollary 13]{Brendle_Guzman_Hrusak_Raghavan_2025} and \cite[Theorem 2.26]{laflamme1996_filter_games_combinatorial_properties_strategies}
\begin{lemma}\label{10:lemma-Shelah-Steprans}
    Let $\mathcal{I}$ be an ideal on $\omega$. Then the following are equivalent. 
    \begin{enumerate}
        \item $\mathcal{I}$ is Shelah-Stepr\=ans. 
        \item For every $\defset{X_n}{n\in \omega} \subset (\mathcal{I}^{<\omega})^{+}$ there exists $A\in \mathcal{I}$ such that for every $n\in \omega$  there are infinite many $x\in X$ with $x\subset A$. 
    \end{enumerate}
\end{lemma}
\begin{proof}
    Both of the conditions are equivalent to the existence of a winning strategy for player I in the game $\mathfrak{G}(\mathcal{I}^*, [\omega]^{<\omega}, \mathcal{I}^{+})$. The equivalence with the Shelah-Stepr\=ans property is in \cite[Corollary 13]{Brendle_Guzman_Hrusak_Raghavan_2025}, and the equivalence with the second condition is in \cite[Theorem 2.26]{laflamme1996_filter_games_combinatorial_properties_strategies}.
\end{proof}

\begin{theorem}\label{theorem_1_FIN}
    Let $\mathcal{I}$ be an ideal on $\omega$ such that $CCP(\mathcal{I})$ holds. Then the following are equivalent:
    \begin{enumerate}
        \item $\mathcal{I}$ is Shelah-Stepr\=ans,
        \item $\text{fin}\times \text{fin} \leq_{K} \mathcal{I}$.
    \end{enumerate}
    
\end{theorem}
\begin{proof}
    By the characterizations with the existence of winning strategies in table \ref{tab:games}, $\text{fin}\times\text{fin}\leq_{K} \mathcal{I}$ implies $\mathcal{I}$ is Shelah-Stepr\=ans at the same time. Alternatively, this follows by Lemma 9 and Lemma 10 in \cite{Brendle_Guzman_Hrusak_Raghavan_2025}. Now we prove that, assuming $CCP(\mathcal{I})$, the ideal $\mathcal{I}$ is either not Shelah-Stepr\=ans or $\text{fin}\times\text{fin}\leq_{K} I$. 

    For every $X\subset [\omega]^{<\omega}$, we denote 
        $D_X = P([\omega]^{<\omega} \backslash X)$.
    Consider the ideal $\mathfrak{J}$ on $P([\omega]^{<\omega})$ $\sigma$-generated by the sets $D_X$, with $X\in (\mathcal{I}^{<\omega})^+$. We will apply $CCP([\mathcal{I}]_{<\omega})$ to $\mathfrak{J}$.

    If $[\mathcal{I}]_{<\omega}\in \mathfrak{J}$, then there is $\defset{X_n}{n\in \omega}\subset (\mathcal{I}^{<\omega})^+$ such that $[\mathcal{I}]_{<\omega}\subset \bigcup_{n\in \omega} D_{X_n}$. Consequently, for every $A\in \mathcal{I}$, there is $n\in \omega$ with $[A]^{<\omega}\in D_{X_n}$, then $X_n \cap ([A]^{< \omega}) = \emptyset$, i.e. for every $x\in X_n$ we have $x\cap (\omega\backslash A) \not= \emptyset$. Therefore, by Lemma \ref{10:lemma-Shelah-Steprans}, $\defset{X_n}{n\in \omega}$ witnesses that $\mathcal{I}$ is not a Shelah-Stepr\=ans ideal. 

    Now, we consider the case $[\mathcal{I}]_{<\omega}\not\in \mathfrak{J}$. 

    \begin{claim}
        For every $H \subset P([\omega]^{<\omega})$, if $H\not\in\mathfrak{J}$, then $\bigcup H \in (\mathcal{I}^{<\omega})^*$.
    \end{claim}
    \begin{proof}
        We have that $[\omega]^{<\omega}\backslash (\bigcup H) \not\in (\mathcal{I}^{<\omega})^+$ holds because $H\subset D_{[\omega]^{<\omega} \backslash\bigcup H}$, then $[\omega]^{<\omega}\backslash (\bigcup H)\in \mathcal{I}^{<\omega}$.     
    \end{proof}

    The respective tree $T\subset ([\omega]^{<\omega})^{<\omega}$ from Corollary \ref{corollary:main-tool} testifies that $\mathcal{I}$ is not a weak P-ideal, because for every $x\in [T]$ we have $rng(x)\subset y$ for some $y\in [\mathcal{I}]_{<\omega}$, then there is $B\in \mathcal{I}$ such that $rng(x)\subset [B]^{<\omega}$, thus $\bigcup rng(x) \subset B$, and finally $\bigcup rng(x)\in \mathcal{I}$.
\end{proof}

Let us now turn our attention to the game $\mathfrak{G}(\mathcal{I}^+,[\omega]^{<\omega}, \mathcal{I}^+)$. The following Lemma is stated without proof as part of the Theorem 2.20 in \cite{laflamme1996_filter_games_combinatorial_properties_strategies}. We write a proof for completeness. 

\begin{lemma}[Laflamme \cite{laflamme1996_filter_games_combinatorial_properties_strategies}, Theorem 2.20]\label{5:lemma}
    Let $\mathcal{I}$ be an ideal on $\omega$ and consider the game $\mathfrak{G}(\mathcal{I}^+,[\omega]^{<\omega},\mathcal{I}^+)$. Player II has a winning strategy if and only if there exists a family $\defset{X_n}{n\in \omega}$ of subsets of $[\omega]^{<\omega}$ such that for every $n\in \omega$ and $Y\in \mathcal{I}^+$ we have $X_n \cap[Y]^{<\omega}\not=\emptyset$, and for all $A\in \mathcal{I}$, there is $n\in \omega$ such that for every $x\in X_n$, $x\cap (\omega\backslash A)\not=\emptyset$ holds. 
\end{lemma}
\begin{proof}
    Assume $\defset{X_n}{n\in \omega}$ is as stated. Define a strategy for player II: if player I plays $Y_n$ on their $n$-th turn, then player II will play any $x\in X_n \cap Y_n$. We claim this is a winning strategy. Assume that the succession $\defset{x_n}{n\in \omega}\subset [\omega]^{<\omega}$ correspond to a play of player II. If $A\in \mathcal{I}$, by hypothesis $x_n\cap (\omega\backslash A) \not=\emptyset$ for some $n$. Then $\bigcup_{n\in \omega}x_n \not\subset A$. Therefore $\bigcup_{n\in \omega}x_n \in \mathcal{I}^+$.

    Now, assume that player II has a winning strategy. Let $T\subset ([\omega]^{<\omega})^{<\omega}$ be a tree coding the strategy: for $k\in \omega$, $d=(d_0,...,d_{k-1}) \in T$ if and only if $d$ lists the first $k$ plays of II, in some game, playing according to the winning strategy. 
    \begin{claim}
        The collection $\defset{\bigcup(succ(d))}{d\in T}$ has the desired properties.     
    \end{claim}
    \begin{proof}
        Let $d\in T$ and $Y\in \mathcal{I}^+$. Since $T$ codes an strategy, if player II plays $d=(d_0,\dots, d_n)$, and player $I$ responds with $Y$, then player II will respond with some $d_{n+1}\in [Y]^{<\omega}$. Therefore $d_{n+1}\in succ(d)\cap [Y]^{<\omega}$.
        
        We prove the rest by contradiction. Assume there is $A\in \mathcal{I}$ such that for every $d\in T$ there exists $x_d \in succ(d)$ with $x_d\cap (\omega\backslash A)=\emptyset$. Then, there is a branch $(x_{d_n}:n\in \omega)$ of $T$ such that $x_{d_n}\cap (\omega\backslash A) = \emptyset$ for every $n\in \omega$. Thus $(\bigcup_{n\in \omega}x_{d_n} )\cap (\omega\backslash A)=\emptyset$.  Therefore, $\bigcup_{n\in \omega} x_{d_n}\in \mathcal{I}$. This is a contradiction, since $T$ codes a winning strategy and every branch should witness that II wins.  
    \end{proof}
    
\end{proof}

With more hypothesis over $\mathcal{I}$, we have that the existence of a winning strategy for player II is characterized by $\mathcal{I}$ being $F_\sigma$. The following proposition appears as Claim 2.7 in \cite{Michael_David_2011_Comparison_Game_Borel_Ideal}.

\begin{proposition}[Hru\v{s}\'ak and Meza \cite{Michael_David_2011_Comparison_Game_Borel_Ideal}]\label{6:proposition_Michael_David_game_Fsigma}
 Let $\mathcal{I}$ be a Borel ideal on $\omega$. Then the following are equivalent:
\begin{enumerate}
    \item Player II has a winning strategy in the game $\mathfrak{G}(\mathcal{I}^+,[\omega]^{<\omega}, \mathcal{I}^+)$,
    \item $\mathcal{I}$ is $F_\sigma$.
\end{enumerate}
\end{proposition}

The proof of the last proposition in \cite{Michael_David_2011_Comparison_Game_Borel_Ideal} leads us to a more general result. 

\begin{proposition}\label{9:proposition_Fsigma_game}
    Let $\mathcal{I}$ an ideal on $\omega$ such that $CCP(\mathcal{I})$ holds. The following are equivalent:
    \begin{enumerate}
        \item Player II has a winning strategy in the game $\mathfrak{G}(\mathcal{I}^+,[\omega]^{<\omega}, \mathcal{I}^+)$,
        \item $\mathcal{I}$ is $F_\sigma$.
    \end{enumerate}
\end{proposition}
\begin{proof}
    The proof of Proposition \ref{6:proposition_Michael_David_game_Fsigma} in \cite{Michael_David_2011_Comparison_Game_Borel_Ideal} use the Hurewicz’ Separation Property, applied to $\mathcal{I}$. By Theorem \ref{11:theorem-HurewiczProperty}, the same proof apply for every $\mathcal{\mathcal{I}}$ such that $CCP(\mathcal{I})$ holds.
\end{proof}

\begin{theorem}
    Let $\mathcal{I}$ be an ideal on $\omega$ such that $CCP(\mathcal{I})$ holds. Then the following are equivalent:
    \begin{enumerate}
        \item  $\mathcal{I}$ is $P^+(tree)$,
        \item $\mathcal{I}$ is $F_\sigma$.
    \end{enumerate}

\end{theorem}
\begin{proof}

    By \cite[Theorem 2.20]{laflamme1996_filter_games_combinatorial_properties_strategies}, an ideal is not $P^+(tree)$ if and only if the player I has a winning strategy in the game $\mathfrak{G}(\mathcal{I}^+, [\omega]^{<\omega}, \mathcal{I}^+)$, and by Proposition \ref{9:proposition_Fsigma_game} player II has a winning strategy in the same game if and only if $\mathcal{I}$ is $\mathcal{F}_\sigma$. Then, an ideal $\mathcal{I}$ cannot satisfy both of those properties at the same time. We apply $CCP(I)$ to prove that at least one property holds for such an $\mathcal{I}$. 

    Consider the ideal $\mathfrak{J}$ $\sigma$-generated by the sets $D_X=\defset{Z\subset [\omega]^{<\omega}}{X\cap Z = \emptyset}=P([\omega]^{<\omega}\backslash X)$, with $X\subset [\omega]^{<\omega}$ such that, for every $Y\in \mathcal{I}^+$, $X\cap [Y]^{<\omega}\not=\emptyset$. Apply $CCP([\mathcal{I}]_{<\omega})$ to $\mathfrak{J}$. 

    Consider the case where $[\mathcal{I}]_{<\omega}\in\mathfrak{J}$, then $[\mathcal{I}]_{<\omega}\subset \bigcup_{n\in \omega} D_{X_n}$, with some $\defset{X_n}{n\in \omega}\subset [\omega]^{<\omega}$ such that for every $Y\in \mathcal{I}^{+}$, $X_n\cap [Y]^{<\omega}\not=\emptyset$ holds. If $A\in \mathcal{I}$, then $[A]^{<\omega}\in D_{X_n}$ for some $n$, and then $[A]^{<\omega}\cap X_n = \emptyset$. Then, for every $x\in X_n$, we have $x\cap (\omega\backslash A)\not= \emptyset$. Therefore, by Lemma \ref{5:lemma} and Proposition \ref{9:proposition_Fsigma_game}, $\mathcal{I}$ is $F_\sigma$.

    For the case $[\mathcal{I}]_{<\omega} \not\in\mathfrak{J}$, we first need to prove the following: 

    \begin{claim}
        For every $H\subset P([\omega]^{<\omega})$ such that $H\not\in \mathfrak{J}$, there exists $B\in \mathcal{I}^+$ with $[B]^{<\omega}\subset \bigcup H$.    
    \end{claim}
    \begin{proof}
        Suppose the claim fails. Then for every $Y\in \mathcal{I}^+$ there is $b\in [Y]^{<\omega} \backslash (\bigcup H)$, then the set
    $$L=\defset{b\in [\omega]^{<\omega}}{(\exists Y\in \mathcal{I}^+)(b\in [Y]^{<\omega}\backslash(\bigcup H))}$$
    satisfies that for every $Y\in \mathcal{I}^+$, $L\cap [Y]^{<\omega}\not=\emptyset$ hold. But $H \subset D_{L}$, which is a contradiction with $H\not\in \mathfrak{J}$. 
    \end{proof}

    Let $T\subset([\omega]^{<\omega})^{<\omega}$ as in Corollary \ref{corollary:main-tool}. By the last claim, for every $s\in T$ there exists $A_s\in \mathcal{I}^+$ such that $[A_s]^{<\omega}\subset succ(s)$. Also, for every $x\in [T]$ there exists $A\in [\mathcal{I}]_{<\omega}$ such that $x\subset [A]^{<\omega}$. Then, $\bigcup x\in \mathcal{I}$. Therefore, $T$ witnesses that $\mathcal{I}$ is not $P^+(tree)$.
\end{proof}

Let $X\subset E$, with $E$ a Polish space. We say that $X$ is nowhere dense if for every non-empty open set $U$, $X\cap U$ is not dense in U. $X$ is said to be a meager set if it is a countable union of nowhere dense sets. 
Remember that we say that $X$ has the Baire property if there is an open set $U$ such that $X\Delta U$ is a meager set. 

Consider $F\subset \omega^\omega$. We say that $F$ is bounded if there exists $f\in \omega^\omega$ such that for every $g\in F$, $g(n)\leq f(n)$ for almost every $n\in \omega$. If it is the case, $f$ is said to be an upper bound of $F$.  For every $ A \subseteq [\omega]^{\omega} $, define $ e_{A} : \omega \to \omega $ such that $ e_{A}(n) $ is the $ n $-th element in $ A $ according to the order of $ \omega $.

\begin{theorem}[Talagrand]\label{1}
        Let $\mathcal{I}$ be an ideal on $\omega$. The following are equivalent:
        \begin{enumerate}
            \item $\mathcal{I}$ has the Baire property,
            \item  $\mathcal{I}$ is meager,
            \item there exists $\defset{P_n}{n\in \omega}$ interval partition of $\omega$ such that for all $ A\in [\omega]^{\omega}$ we have $\bigcup_{n\in A} P_n  \in \mathcal{I}^{+}$,
            \item $\defset{e_A}{A\in \mathcal{I}^*}$ is bounded.
        \end{enumerate}
\end{theorem}

The following theorem is a known result. 

\begin{theorem}\label{2}
        There are no meager Q-ideals. 
    \end{theorem}
    \begin{proof}        
        Let $ \mathcal{I} $ be a meager ideal. By Theorem \ref{1}, we have that $ \{ e_A \mid A \in \mathcal{I}^* \} $ is bounded. Let $ f $ be an increasing upper bound. Consider the partition 
        \[ 
        \left\{ [f(2n), f(2(n+1))) \mid n \in \omega \right\}.
        \] 
        Then, for every $ A \in \mathcal{I}^* $, there exists $ n \in \omega $ such that for all $ m \geq n $, $ e_A(m) \leq f(m) $. Then, $e_A(2n) \leq f(2n)$. If $e_A (2n)<f(2n)$, by pigeon hole principle there exists $m<n$ such that $e_A(m),e_A(m+1)\in \left[f(2l),f(2(l+1))\right)$ for some $l<n$. If $e_A(2n)= f(2n)$, then $e_A(2n), e_A(2n +1)\in \left[f(2n),f(2(n+1))\right)$.
    \end{proof}

By the results in this section, and Theorem \ref{theorem_3_solecki_ccp_analytic_sets}, we obtain the following corollaries.

\begin{corollary}
    Every dichotomy in the theorems presented in this section holds when $\mathcal{I}$ is analytic. Furthermore, in any model of CCP$+$DC, the dichotomies hold for any ideal on $\omega$. In particular, all these dichotomies hold in the Solovay Models. We have exactly the analogue result for the determinacy of games in Table \ref{tab:games}.
    \end{corollary}

The results in this section provides as corollary the relative consistency of the dichotomies presented. This is because CCP holds in Solovay models. But the construction of Solovay models needs the existence of an inaccessible cardinal. Thus, the relative consistency that we have proved is with respect to ZFC plus the existence of an inaccessible cardinal. We unknown the following.  

    \begin{question}
        Is it consistent with ZF (without the need of a large cardinal hypotheses) that dichotomies in this section hold for every ideal on $\omega$?   
    \end{question}

\section{No Dichotomies in $L(\mathbb{R})[\mathcal{U}]$}

    Let $L(\mathbb{R})$ be a Solovay model. Forcing with $([\omega]^{\omega}, \supseteq^*)$ adds a selective ultrafilter $\mathcal{U}$. A natural matter is to verify what properties in $L(\mathbb{R})$ still hold in $L(\mathbb{R})[\mathcal{U}]$. This vein of research was initiated by Stevo Todorcevic and Carlos Di Prisco.  For example, in \cite{CCP_Todorcevic_DiPrisco}, they prove that OCA holds in $L(\mathbb{R})$ (using CCP) and it is true in $L(\mathbb{R})[\mathcal{U}]$. We will see that the dichotomies in section \ref{section:dichotomies} does not hold in $L(\mathbb{R})[\mathcal{U}]$. In fact, the following hold.
    
    \begin{proposition}
        Let $\mathcal{U}$ be a selective ultrafilter on $\omega$. Then:
        \begin{enumerate}
            \item\label{item-1} $\mathcal{U}$ is $\omega$-hitting but  $\mathcal{ED}_{fin}\not\leq_{KB} \mathcal{U}^*$,
            \item\label{item-2} $\mathcal{U}$ is +-Ramsey but it is not countable generated,
            \item\label{item-3} $\mathcal{U}$ is tight but  $\mathcal{WR}\not\leq_{K} \mathcal{U}^*$,
            \item\label{item-4} $\mathcal{U}\not\leq_K nwd$ but, for every $X\in \mathcal{U}$, $\mathcal{ED}\not\leq_K \mathcal{U}^*\restriction X$.
            \item\label{item-5} $\mathcal{U}$ is Shelah-Stepr\=ans but $fin\times fin \not \leq_K \mathcal{U}^*$, and
            \item\label{item-6} $\mathcal{U}$ is $P^+(tree)$ but not $F_\sigma$.   
        \end{enumerate}
    \end{proposition}
    \begin{proof}
        For ultrafilters, the following is well known: the notions \textit{weak Ramsey, +-Ramsey} and \textit{selective} are equivalent; while every (non-principal) ultrafilter is \textit{tight} and \textit{not countable generated}. Then, \ref{item-2} and \ref{item-3} hold. 
        
        The following is also well known for ultrafilters: the properties \textit{weak P-filter, P$^+$(tree)-filter} and \textit{P-point} are also equivalent, player II has never a winning strategy in game $\mathfrak{G}(\mathcal{U},[\omega]^{<\omega},\mathcal{U})$, and player I cannot have one for the case of $\mathcal{U}$ being a P-point (refer Theorem 4.4.4 in \cite{BartoszynskiJudah1995}). Then, \ref{item-5} and \ref{item-6} hold. 

        \begin{claim}
            Every ultrafilter on $\omega$ is $\omega$-hitting.
        \end{claim}
        \begin{proof} 
            Let $\mathcal{V}$ be an ultrafilter on $\omega$ and $\defset{X_n}{n\in \omega}\subset [\omega]^{\omega}$. Consider $\defset{A_n}{n\in \omega}\subset \mathcal{V}$ such that for every $n\in \omega$, $A_n =X_n$ if $X_n\in \mathcal{V}$, and $A_n=\omega\backslash X_n$ in other case. Let $A\in \mathcal{V}$ such that $A\subset^* A_n$ for every $n\in \omega$, and consider $B\subset A$ such that $B\in \mathcal{V}$ and $|B\backslash A|=\omega$. Thus, $B$ witnesses the $\omega$-hitting property for $\defset{X_n}{n\in \omega}$.       
        \end{proof}
        Since $\mathcal{U}$ is $Q$-point, then it is $Q^+[\omega]$. Therefore, \ref{item-1} holds.

    For every $X\in \mathcal{U}$, $\mathcal{U}\restriction X$ is still a selective ultrafilter. For every ideal $\mathcal{I}$, $\mathcal{ED}\leq_K \mathcal{I}$ if and only if there exists a partition of $\omega$ into sets in $\mathcal{I}$ with every selector in $\mathcal{I}$ (see \cite{Hrusak2011-CombinatoricsofFiltersandIdeals}).  Then, an ultrafilter is selective if and only if $\mathcal{ED}$ is not below its dual in the Katetov order. Also, every tight ideal is not below $nwd$ (see \cite{dow-figueroa-guzman-categoryDichotomyDOW2026103717}), therefore $\mathcal{U}\not\leq_K nwd$ and \ref{item-4} holds.

    \end{proof}
    
\section{The CCP game}
    D.A Martin proved that the determinacy of the following game implies CCP (see \cite{solecki1994covering}). Let $I$ be a family of closed subsets of $\omega^\omega$ and $X\subset \omega^\omega$, define the game $\Gamma(I,X)$ as follows: in every turn $n$, player I plays some $A_n \in I$ and player II plays some $\sigma_n \in \omega^{<\omega}$ such that $\langle \sigma_n \rangle \cap A_n = \emptyset$, with $\sigma_{n-1}\subsetneq \sigma_n$ if $n\geq 1$. 
    \begin{center}
    \begin{tabular}{l|l|l|l|l|l|l}
    Player I  & $ A_0 \in I $ &                     & $\dots$ & $A_n \in I$ &                     & $\dots$ \\ \hline
    Player II &             & $\sigma_0$ & $\dots$ &             & $\sigma_n $ & $\dots$
    \end{tabular},
    \end{center}
    Player II wins if and only if $\bigcup_{n\in \omega} \sigma_n \in X$. 

     \begin{theorem}[Martin]\label{10:theorem_Martin}
       Let $I$ be a family of closed subsets of $\omega^\omega$ and $\mathfrak{I}$ 
        the $\sigma$-ideal $\sigma$-generated by $I$. Let $X\subset \omega^\omega$, then the following hold for the game $\Gamma(I,X)$.
        \begin{enumerate}
            \item If player I has a winning strategy then $X\in \mathfrak{I}$.
            \item If player II has a winning strategy then there is a $G_\delta$ set $G\subset X$, such that $G\not\in\mathfrak{I}$.
        \end{enumerate}
    \end{theorem}
    \begin{corollary}
        Let $X\subset \omega^\omega$. If the game $\Gamma(I,X)$ is determined for every family $I$ of closed subsets of $\omega^\omega$, then $CCP(X)$ holds.
    \end{corollary}
 
    \begin{corollary}\label{13:corollary}
        If $\Gamma(I,X)$ is determined for every $X\subset \omega^\omega$ and every family $I$ of closed subsets of $\omega^\omega$, then CCP holds. 
    \end{corollary}
    \begin{proof}
        This follows directly by Theorem \ref{10:theorem_Martin} and Proposition \ref{12:proposition}.
    \end{proof}

    Theorem \ref{10:theorem_Martin} and the results in Section \ref{section:dichotomies} make us wonder about the relation between the Closed-Sets Covering Property and the determinacy of games. Theorem \ref{10:theorem_Martin} stablish one direction: determinacy of certain games implies CCP holds. In particular, the Axiom of Real Determinacy\footnote{The Axiom of Real Determinacy state the determinacy of the games where the players plays real numbers} implies CCP. But the results in section \ref{section:dichotomies} shows the other direction: CCP implies determinacy of certain games. In fact, this correspondence is an equivalence, we prove that CCP implies the determinacy of the Martin's game, thus CCP is characterized by the determinacy of these games. 
    
    \begin{theorem}
        Let $I$ be a family of closed subsets of $\omega^\omega$ and consider $\mathfrak{I}$ the $\sigma$-ideal $\sigma$-generated by $I$. Let $X\subset \omega^\omega$, then the following hold for the game $\Gamma(I,X)$.
        \begin{enumerate}
            \item Player I has a winning strategy if and only if $X\in \mathfrak{I}$.
            \item Player II has a winning strategy if and only if there exists a $G_\delta$ set $G\subset X$ such that $G\not\in\mathfrak{I}$.
        \end{enumerate}    
    \end{theorem}
    \begin{proof}  
        The implications assuming winning strategies correspond to the Theorem \ref{10:theorem_Martin}. We will prove the rest.

        Assume that $X\in \mathfrak{I}$ and let $\defset{A_n}{n\in \omega} \subset I$ such that $X\subset \bigcup_{n\in \omega} A_n$. Then player I always win with the strategy of playing $A_n$ in every turn $n$. 

        Now assume that there is a $G_\delta$ set $G\subset X$ with $G\not\in \mathfrak{I}$. 
        By Lemma \ref{7:lemma_open_inters}, we can assume that, for every open set $U$, if $G\cap U \not= \emptyset$ then $G\cap U \not\in \mathfrak{I}$.
        Let $\defset{V_n}{n\in \omega}$ be a family of open subsets of $\omega^\omega$ such that $G= \bigcap_{n\in \omega} V_n$.
        
        We stablish the strategy for player II. The construction is similar to the construction in the proof of Proposition \ref{proposition_1_arbol}. We construct the strategy such that, for every $n$, if it has been played the following:
        \begin{center}
        \begin{tabular}{l|l|l|l|l|l}
            Player I  & $ A_0 $ &                     & $\dots$ & $A_{n-1} $ &                     \\ \hline
            Player II &             & $\sigma_0$ & $\dots$ &             & $\sigma_{n-1} $ 
        \end{tabular};
        \end{center}
        and player I plays $A_n\in I$ in the next turn, player II plays $\sigma_n\in \omega^{<\omega}$ such that the following holds: 
        \begin{enumerate}
            \item $\cone{\sigma_n}\cap G\not=\emptyset$.
            \item $\langle\sigma_n\rangle \cap A_n = \emptyset$,
            \item $\cone{\sigma_n} \subset V_n$,
            \item $\sigma_{n-1} \subsetneq \sigma_{n}$ when $n\geq 1$.
        \end{enumerate} 
        
        Observe that, with these conditions, such a strategy is a winning strategy, 
        since $\sigma = \bigcup_{n\in \omega}\sigma_n \in G\subset X$. 
        Now, we only need to construct this strategy recursively. 
        
        In the turn $0$, player I plays some $A_0 \in I$. 
        We have that $ G\not\subset A_0$, because $G\not\in \mathfrak{I}$. 
        Since $A_0$ is a closed set, $V_0$ is an open set, $G\subset V_0$ and $G\not\subset A_0$, we can choose $\sigma_0 \in \omega^{<\omega}$ such that:
            \begin{enumerate}[a.]
                \item $\langle\sigma_0\rangle \cap A_0 = \emptyset$ ,
                \item $\cone{\sigma_0}\cap G\not=\emptyset$.
                \item $\cone{\sigma_0} \subset V_0$.
            \end{enumerate}
        Player II responds $\sigma_0$.

        Suppose, for $k\in \omega$, that II has played its first $k$ turns as follows: 

        \begin{center}
        \begin{tabular}{l|l|l|l|l|l}
            Player I  & $ A_0 $ &                     & $\dots$ & $A_k $ &                     \\ \hline
            Player II &             & $\sigma_0$ & $\dots$ &             & $\sigma_k $ 
        \end{tabular}.
        \end{center}
        Assume also that the construction hypotheses hold.

        In the next turn, player I plays some $A_{k+1} \in I$. 
        By construction hypothesis $G\cap \cone{\sigma_k}\not=\emptyset$, then $G\cap \cone{\sigma_k}\not\in \mathfrak{I}$. Thus  $G\cap \cone{\sigma_k} \not\subset A_{k+1}$. 
        Since $A_{k+1}$ is closed, $V_{k+1}$ is open, $G\cap \cone{\sigma_k} \subset V_{k+1}$ and $G\cap \cone{\sigma_k} \not\subset A_{k+1}$, we can choose $\sigma_{k+1}$ such that:

        \begin{enumerate}[a.]
            \item $\sigma_{k} \subset \sigma_{k+1}$.
            \item $\langle\sigma_{k+1}\rangle \cap A_{k+1} = \emptyset$,
            \item $\cone{\sigma_{k+1}}\cap G\not=\emptyset$.
            \item $\cone{\sigma_{k+1}} \subset V_{k+1}$,
        \end{enumerate} 
        With this we finish the construction of the strategy.

    \end{proof}

    \begin{corollary}
        For every $X\subset P(\omega)$, if $CCP(X)$ holds then $\Gamma(I,X)$ is determined for every $I$ family of closed subsets of $P(\omega)$. If CCP holds, then $\Gamma(I,X)$ is determined for every $X\subset P(\omega)$ and $I$ family of closed subsets of $P(\omega)$.
    \end{corollary}

\section*{Acknowledgements}
The authors were partially supported by the PAPIIT grant IA 104124 and the SECIHTI grant CBF2023-2024-903. The second author was additionally supported by the Austrian Science Fund (FWF) [10.55776/STA139].

\section*{LLMs usage declaration} 
There were no use of LLMs based tools in the production of this work.

\end{document}